\documentclass[12pt]{amsart}

\usepackage{mathptmx}
\usepackage{enumerate}
\usepackage{amssymb}
\usepackage{amsmath}
\usepackage{amsthm}
\usepackage{latexsym}
\usepackage{hyperref}

\newtheorem{theorem}{Theorem}[section]

\numberwithin{equation}{section}

\begin{document}

\title[Real analyticity of logarithmic capacity]{Real analyticity of logarithmic capacity under holomorphic motions}
\author[Stamatis Pouliasis]{Stamatis Pouliasis}
\address{Department of Mathematics,
University of Thessaly,
3rd km Old National Road Lamia – Athens, 35100, Lamia, Greece.}
\email{{spouliasis@uth.gr}}

\date{22 December 2026}
\thanks{}

\begin{abstract}
We prove that the logarithmic capacity of a
compact set in the complex plane varies real analytically under
a holomorphic motion of the Riemann sphere fixing the point at infinity.
\end{abstract}

\maketitle

\section{Introduction}

Let $K$ be a compact subset of the complex plane $\mathbb{C}$ and let $P(K)$ denote the family of Borel probability measures on $K$. The logarithmic energy of $\mu\in P(K)$ is defined by
\begin{equation}\label{eq:energy}
I(\mu)=\iint\log\frac{1}{|z-w|}d\mu(z)d\mu(w),
\end{equation}
and its logarithmic potential is the superharmonic function
$$U_\mu(z)=\int\log\frac{1}{|z-w|}d\mu(w),\qquad z\in\mathbb{C}.$$
The Robin constant $V(K)$ and the logarithmic capacity
$\operatorname{cap}(K)$ of $K$ are defined by
\begin{equation}\label{eq:capacity}
  V(K)=\inf_{\mu\in P(K)}I(\mu),
  \qquad
  \operatorname{cap}(K)=\exp\bigl(-V(K)\bigr).
\end{equation}
When $\operatorname{cap}(K)>0$, the infimum in \eqref{eq:capacity} is attained by a unique measure $\mu_K\in P(K)$, which is called the equilibrium measure of $K$. For more information about logarithmic capacity, we refer the reader to the book \cite{ransford}.

A classical subject of study in geometric function theory is the behavior of logarithmic capacity $\operatorname{cap}(K)$, when the compact set $K$ is changing via a discrete or continuous family of transformations. In this paper, the variations that will be examined are holomorphic motions. A holomorphic motion of a set $A$ in the Riemann sphere $\hat{\mathbb{C}}$, parametrized by the unit disc $\mathbb{D}$, is a map
$h:\mathbb{D}\times A\to\hat{\mathbb{C}}$
satisfying the following conditions:
\begin{enumerate}[(i)]
\item$h(0,z)=z$, for all $z\in A$,
\item for each fixed $z\in A$, the map $\lambda\mapsto h(\lambda,z)$
is holomorphic on $\mathbb{D}$,
\item for each fixed $\lambda\in\mathbb{D}$, the map $z\mapsto h(\lambda,z)$ is 
injective on $A$.
\end{enumerate}
Although there is no continuity assumption on $h$ with respect to the variables $z$ or $(\lambda,z)$, this property is a consequence of a result known as the $\lambda$-lemma, proved by Ma\~{n}\'{e}, P. Sad, D. Sullivan \cite{Mane}. Another fundamental result about holomorphic motions, proved by S{\l}odkowski \cite{Slodkowski}, is that a holomorphic motion of any set can be extended to a holomorphic motion of the whole Riemann sphere parametrized by $\mathbb{D}$. Due to this extendability result, in what follows we will always suppose that the holomorphic motions $h(\lambda,z):=h_{\lambda}(z)$ considered are defined in the Riemann sphere and we will further assume that $h_{\lambda}(\infty)=\infty$. For more information about holomorphic motions and their applications we refer the reader to \cite{Astala-Iwaniec-Martin,Astala-Martin} and the references therein.

A well known result about logarithmic capacity, due to Yamaguchi \cite{yamaguchi}, states that logarithmic capacity varies subharmonically under holomorphic motions (and more generally under analytic multifunctions). More recently, Ransford, Younsi and Ai \cite{holomorphic-motion} proved that logarithmic capacity varies continuously under holomorphic motions. For more results about holomorphic motions or other transformations of compact sets or condensers, see e.g. \cite{Dubinin,Earle-Mitra,FRY23,Goluzin,pouliasis,PRY19,Pouliasis21,PouliasisJGA21,Pouliasis23,ransford,holomorphic-motion,Younsi25}.

It seems natural to ask whether logarithmic capacity varies smoothly under holomorphic motions. To see why the differentiability property is more delicate than mere continuity, we will consider the minimum energy problem in the following way. For $\sigma\in P(K)$ having finite logarithmic energy, consider the measure $\sigma\circ h_\lambda^{-1}$ on $K_{\lambda}:=h_{\lambda}(K)$ and note (as we shall see in the proof of our main result) that the function
$\lambda\mapsto I(\sigma\circ h_\lambda^{-1})$ is harmonic on $\mathbb{D}$. It follows that, the Robin constant of $K_{\lambda}$ is a lower
envelope of harmonic functions,
$$V(K_\lambda)=\inf_{\substack{\sigma\in P(K)\\I(\sigma)<\infty}}I(\sigma\circ h_\lambda^{-1}).$$
It is well known that the lower envelope of a family of harmonic functions can fail to be
differentiable. Our purpose in this paper is to show that actually, both the logarithmic capacity and the Robin constant vary real analytically under holomorphic motions of the Riemann sphere fixing the point at infinity.

\begin{theorem}\label{thm:motion}
Let $K\subset\mathbb{C}$ be a compact set of positive logarithmic capacity,
and let $h$ be a holomorphic motion of the Riemann sphere, satisfying $h_{\lambda}(\infty)=\infty$ for all $\lambda\in\mathbb{D}$.
Then the functions
$$F(\lambda):=\operatorname{cap}(K_\lambda),\qquad V(\lambda):=V(K_\lambda)$$
are real analytic on $\mathbb{D}$.
\end{theorem}

The proof of Theorem \ref{thm:motion} in Section \ref{sec:proof} has three parts. We first
use Harnack's inequality in Subsection \ref{sec:transport} to compare the energies of a transported measure at different parameter values.
In Subsection \ref{sec:equilibrium} we use Frostman's theorem to
derive an orthogonality relation for the equilibrium measures
and prove that the associated energy form is positive definite.
In Subsection \ref{sec:approximation} we use this relation to
construct uniformly bounded holomorphic functions on a bidisk
that interpolate the capacity at finitely many parameter values.
Montel's theorem and the continuity theorem of Ransford, Younsi
and Ai then yield real analyticity.

\section{Proof of Theorem \ref{thm:motion}}\label{sec:proof}

\subsection{The energy of a transported measure}\label{sec:transport}
We will denote by $D(a,r)$ the open disc with center at $a\in\mathbb{C}$ and radius $r>0$. Fix $0<R<1$. Since $K$ is compact, from the joint continuity of the holomorphic motion $h$ and the assumption $h_{\lambda}(\infty)=\infty$, $\lambda\in\mathbb{D}$, we obtain that
$$M:=1+\sup_{\lambda\in\overline{D(0,R)}}\operatorname{diam}(K_\lambda)<+\infty.$$
For $\lambda\in D(0,R)$ and $z,w\in K$, let
\begin{equation}\label{eq:positive-kernel}
 g_\lambda(z,w)=\log\frac{M}{|h_\lambda(z)-h_\lambda(w)|},
\end{equation}
and note that, from the definition of $M$ and for distinct $z,w\in K$, $\lambda\mapsto g_\lambda(z,w)$ is a positive
harmonic function on $D(0,R)$. For $0<r<R$, Harnack's inequality
\cite[Theorem~3.4]{abr} gives
\begin{equation}\label{eq:kernel-bounds}
 \frac{R-r}{R+r}\,g_0(z,w)
 \le g_\lambda(z,w)\le
 \frac{R+r}{R-r}\,g_0(z,w),\qquad \lambda\in\overline{D(0,r)}.
\end{equation}
For $\sigma,\tau\in P(K)$, let
$$B_\lambda(\sigma,\tau)=\iint_{K\times K}g_\lambda(z,w)d\sigma(z)d\tau(w),$$
whenever the integral exists. For $\sigma\in P(K)$, note that
\begin{equation}\label{eq:transport-energy}
B_\lambda(\sigma,\sigma)
=\log M+I\big(\sigma\circ h_\lambda^{-1}\big).
\end{equation}
It follows from \eqref{eq:kernel-bounds} that for every
$\lambda\in D(0,R)$,
$$I(\sigma\circ h_\lambda^{-1})<\infty\quad\Longleftrightarrow\quad I(\sigma)<\infty.$$

Fix $\sigma\in P(K)$ with $I(\sigma)<\infty$. We claim that
$\lambda\mapsto B_\lambda(\sigma,\sigma)$ is harmonic on $D(0,R)$.
Since $g_0$ is integrable with respect to $\sigma\times\sigma$,
the diagonal $\{(z,z):z\in K\}$ has zero $\sigma\times\sigma$-measure and $\lambda\mapsto g_\lambda(z,w)$ is
harmonic for $\sigma\times\sigma$-almost every pair $(z,w)$. On the closed disc $|\lambda|\le r<R$,
\eqref{eq:kernel-bounds} provides the integrable majorant
$\frac{R+r}{R-r}g_0$ for $g_{\lambda}$. From the dominated convergence theorem we get that $\lambda\mapsto B_\lambda(\sigma,\sigma)$ is continuous on $D(0,R)$. Also, Fubini's theorem gives that, for every closed disc $\overline{D(a,s)}\subset D(0,R)$,
\begin{eqnarray*}
& &\frac{1}{2\pi}\int_0^{2\pi}B_{a+se^{i\theta}}(\sigma,\sigma)d\theta \\
 &=& \iint_{K\times K}\left(\frac{1}{2\pi}\int_0^{2\pi}g_{a+se^{i\theta}}(z,w)d\theta\right)d\sigma(z)d\sigma(w) \\
 &=& \iint_{K\times K}g_a(z,w)d\sigma(z)d\sigma(w) \\
&=& B_a(\sigma,\sigma).
\end{eqnarray*}
The claim follows from the converse of the mean value property, see e.g. \cite[Theorem 1.24]{abr}. Since $R\in(0,1)$ was arbitrary, from the equality \eqref{eq:transport-energy} we obtain that the function
$\lambda\mapsto I(\sigma\circ h_\lambda^{-1})$ is harmonic on
$\mathbb D$.

Transport under $h_\lambda$ gives a bijection between
the probability measures of finite energy on $K$ and those on
$K_\lambda$. This proves the formula for $V(K_\lambda)$ mentioned in the
introduction and shows that $K_\lambda$ has positive capacity
whenever $K$ does.

Let $\mu_\lambda$ be the equilibrium measure of $K_\lambda$ and
let $\rho_\lambda=\mu_\lambda\circ h_\lambda$ be its pullback to $K$. By \eqref{eq:transport-energy}, $\rho_\lambda$ is
the unique minimizer of $B_\lambda(\sigma,\sigma)$ over $P(K)$.
Let
\begin{equation}\label{eq:min-energy}
 m_\lambda=B_\lambda(\rho_\lambda,\rho_\lambda)
 =\log M+V(\lambda),\qquad \lambda\in\mathbb{D},
\end{equation}
and note that, from the choice of $M$, $m_\lambda>0$, for all $\lambda\in\mathbb{D}$.

\subsection{Equilibrium and signed measures}\label{sec:equilibrium}
Let $\mathcal S$ denote the real linear span $\mathcal S$
of the pullbacks $\rho_s$, $s\in D(0,R)$.
For $s,t\in D(0,R)$, the probability measure
$\rho_t\circ h_s^{-1}$ has finite logarithmic energy by
\eqref{eq:kernel-bounds}. By Frostman's theorem \cite[Theorem 3.3.4]{ransford},
$U_{\mu_s}=V(s)$ on $K_s$ except on a set of zero logarithmic capacity. Since the measure $\rho_t\circ h_s^{-1}$ has finite logarithmic energy, it gives zero mass on every set having zero logarithmic capacity.
It follows that, for all $s,t\in D(0,R)$,

\begin{eqnarray}
\nonumber B_s(\rho_s,\rho_t)&=& \iint_{K\times K}g_s(z,w)d\rho_s(z)d\rho_t(w) \\
\nonumber &=& \log M+\iint_{K\times K}\log\frac{1}{|h_s(z)-h_s(w)|}d\rho_s(z)d\rho_t(w) \\
\nonumber &=& \log M+\iint_{K\times K}\log\frac{1}{|h_s(h_s^{-1}(z))-h_s(w)|}d\mu_s(z)d\rho_t(w) \\
\nonumber &=& \log M+\iint_{K_s\times K_s}\log\frac{1}{|z-a|}d\mu_s(z)d(\rho_t\circ h_s^{-1})(a) \\
\nonumber &=& \log M+\int_{K_s}U_{\mu_s}(a)d(\rho_t\circ h_s^{-1})(a) \\
\nonumber &=& \log M+\int_{K_s}V(s)d(\rho_t\circ h_s^{-1})(a) \\
\label{eq:Bstms} &=& \log M+V(s)=m_s.
\end{eqnarray}
By \eqref{eq:kernel-bounds}, $g_\lambda$ is bounded above by a
constant multiple of $g_s$ for any fixed $\lambda,s\in D(0,R)$.
Thus all mixed terms $B_\lambda(\rho_s,\rho_t)$ are finite.
It follows that the integral defining $B_\lambda$ converges
absolutely on $\mathcal S\times\mathcal S$. Also, equality \eqref{eq:Bstms} and
linearity of $B_{\lambda}$ gives
\begin{equation}\label{eq:orthogonality}
 B_\lambda(\rho_\lambda,\sigma)=m_\lambda\sigma(K),
 \qquad\sigma\in\mathcal{S}.
\end{equation}
For fixed $\sigma,\tau\in\mathcal S$, the function
$\lambda\mapsto B_\lambda(\sigma,\tau)$ is harmonic by the same
argument as in Subsection \ref{sec:transport}, since $g_0$ is
integrable with respect to $|\sigma|\times|\tau|$.

We will show that \eqref{eq:orthogonality} gives an
orthogonal decomposition of each $\sigma\in\mathcal S$ with
respect to $B_\lambda$. For $\sigma\in\mathcal S$ and $\lambda\in\mathbb{D}$, consider the signed measure
$\sigma_\lambda=\sigma-\sigma(K)\rho_\lambda$ on $K$,
and note that
$\sigma_\lambda(K)=\sigma(K)-\sigma(K)\rho_\lambda(K)=0$.
From the equality \eqref{eq:orthogonality} we get
$$B_\lambda(\rho_\lambda,\sigma_\lambda)=m_\lambda\sigma_\lambda(K)=0.$$
Consequently, by symmetry and bilinearity of $B_\lambda$ and
the definition of $m_\lambda$ in \eqref{eq:min-energy},
\begin{eqnarray*}
B_\lambda(\sigma,\sigma)
 &=&\sigma(K)^2 B_\lambda(\rho_\lambda,\rho_\lambda)+2\sigma(K)B_\lambda(\rho_\lambda,\sigma_\lambda)+B_\lambda(\sigma_\lambda,\sigma_\lambda)\\
 &=& m_\lambda\sigma(K)^2+B_\lambda(\sigma_\lambda,\sigma_\lambda).
\end{eqnarray*}
Since $\sigma_\lambda$ has mass zero, we obtain

\begin{eqnarray*}
B_\lambda(\sigma_\lambda,\sigma_\lambda)
&=&\iint_{K\times K}\log\frac{M}{|h_\lambda(z)-h_\lambda(w)|}
d\sigma_\lambda(z)d\sigma_\lambda(w)\\
&=&(\log M)\,\sigma_\lambda(K)^2+I\bigl(\sigma_\lambda\circ h_\lambda^{-1}\bigr)\\
&=& I\bigl(\sigma_\lambda\circ h_\lambda^{-1}\bigr).
\end{eqnarray*}
From the above equalities we obtain that
\begin{equation}\label{eq:positive-form}
 B_\lambda(\sigma,\sigma)
 =m_\lambda\sigma(K)^2
  +I\bigl(\sigma_\lambda\circ h_\lambda^{-1}\bigr).
\end{equation}
It is well known that the logarithmic energy is strictly positive on nonzero compactly
supported signed measures of zero total mass and finite logarithmic energy; see e.g.
\cite[Chapter~I, Lemma~1.8]{saff-totik}. In particular, we have $I\bigl(\sigma_\lambda\circ h_\lambda^{-1}\bigr)>0$, for all $\sigma\in\mathcal S$ and $\lambda\in\mathbb{D}$. Since $m_\lambda>0$,
\eqref{eq:positive-form} shows that $B_\lambda$ is positive definite on $\mathcal S$; that is,
$$B_\lambda(\sigma,\sigma)>0,\qquad\sigma\in\mathcal S\setminus\{0\}.$$

\subsection{Finite-dimensional interpolation and real analyticity}\label{sec:approximation}
Write $D_R=D(0,R)$ and choose a dense sequence $(s_j)_{j\ge1}$
in $D_R$. For each $n$ we shall construct a holomorphic function
$F_n$ on $D_R\times D_R$ such that
$$|F_n|\le M,\qquad F_n(s_j,\overline{s_j})=F(s_j)\quad(1\le j\le n).$$
The uniform bound will allow us to pass to a subsequential
limit $\mathcal F$ satisfying
$\mathcal F(s_j,\overline{s_j})=F(s_j)$ for every $j$.

\emph{Step 1. The equilibrium equations.}
Fix $n$ and choose a real basis $e_1,\ldots,e_d$ of
$$E_n=\operatorname{span}_{\mathbb R}\{\rho_{s_1},\ldots,\rho_{s_n}\},$$
where $d\leq n$ is the dimension of $E_n$.
Define a matrix $Q(\lambda)=\left(Q(\lambda)_{ik}\right)$ and a vector $b=(b_{1},\cdots,b_{d})$ by
$$Q(\lambda)_{ik}=B_\lambda(e_i,e_k)\quad\mbox{and}\quad b_i=e_i(K).$$
In Subsection \ref{sec:equilibrium} we have seen that $Q(\lambda)$ is real
symmetric and its elements are harmonic functions of $\lambda$ on $D_R$.
To see that $Q(\lambda)$ is positive definite, let
$x=(x_1,\ldots,x_d)^{\mathsf T}\in\mathbb R^d\setminus\{0\}$
and put
$$\sigma=\sum_{i=1}^{d}x_i e_i\ne0.$$
By the bilinearity and positive definiteness
of $B_\lambda$ on $\mathcal S$, we obtain
\[
 \begin{aligned}
 x^{\mathsf T}Q(\lambda)x
 &=\sum_{i,k=1}^{d}x_i Q(\lambda)_{ik}x_k\\
 &=\sum_{i,k=1}^{d}x_i x_k B_\lambda(e_i,e_k)\\
 &=B_\lambda\left(\sum_{i=1}^{d}x_i e_i,
                   \sum_{k=1}^{d}x_k e_k\right)\\
 &=B_\lambda(\sigma,\sigma)>0.
 \end{aligned}
\]
Let $v=x+iy\in\mathbb C^d\setminus\{0\}$, where
$x,y\in\mathbb R^d$, and denote by
\[
 v^*=\overline v^{\mathsf T}
 =x^{\mathsf T}-iy^{\mathsf T}
\]
the conjugate transpose of $v$.
Since $Q(\lambda)$ is real
symmetric, we have
\[
 \begin{aligned}
 x^{\mathsf T}Q(\lambda)y
 &=\bigl(x^{\mathsf T}Q(\lambda)y\bigr)^{\mathsf T}\\
 &=y^{\mathsf T}Q(\lambda)^{\mathsf T}x\\
 &=y^{\mathsf T}Q(\lambda)x.
 \end{aligned}
\]
and
\[
 \begin{aligned}
 v^*Q(\lambda)v
 &=(x^{\mathsf T}-iy^{\mathsf T})
   Q(\lambda)(x+iy)\\
 &=x^{\mathsf T}Q(\lambda)x
   +y^{\mathsf T}Q(\lambda)y\\
 &\quad+i\bigl(x^{\mathsf T}Q(\lambda)y
   -y^{\mathsf T}Q(\lambda)x\bigr)\\
 &=x^{\mathsf T}Q(\lambda)x
   +y^{\mathsf T}Q(\lambda)y>0,
 \end{aligned}
\]
where the last inequality follows from the fact that
at least one of $x$ and $y$ is nonzero.

For each $1\le j\le n$, let $x_j=((x_j)_1,\cdots,(x_j)_d)\in\mathbb R^d$ be the
coordinate vector of $\rho_{s_j}$ in this basis, so that
$$\rho_{s_j}=\sum_{k=1}^d (x_j)_k e_k.$$
For $1\le i\le d$, we have
\[
 \begin{aligned}
 (Q(s_j)x_j)_i
 &=\sum_{k=1}^{d} Q(s_j)_{ik}(x_j)_k\\
 &=\sum_{k=1}^{d} B_{s_j}(e_i,e_k)(x_j)_k.
 \end{aligned}
\]
Using the linearity of $B_{s_j}$ in its second argument
and the coordinate expansion of $\rho_{s_j}$, we obtain
\[
 \begin{aligned}
 (Q(s_j)x_j)_i
 &=B_{s_j}\left(e_i,\sum_{k=1}^{d}(x_j)_k e_k\right)\\
 &=B_{s_j}(e_i,\rho_{s_j}).
 \end{aligned}
\]
Since $B_{s_j}$ is symmetric and
$e_i\in E_n\subseteq\mathcal S$, from \eqref{eq:orthogonality}
we have
$$B_{s_j}(e_i,\rho_{s_j})=B_{s_j}(\rho_{s_j},e_i)=m_{s_j}e_i(K)=m_{s_j}b_i.$$
Thus $Q(s_j)x_j=m_{s_j}b$.
Evaluating the expansion of $\rho_{s_j}$ on $K$ gives
\[
 b^{\mathsf T}x_j=\sum_{k=1}^d (x_j)_k e_k(K)
 =\rho_{s_j}(K)=1.
\]
Thus, for every $1\le j\le n$, we have
\begin{equation}\label{eq:node-system}
 Q(s_j)x_j=m_{s_j}b,\qquad b^{\mathsf T}x_j=1.
\end{equation}
In particular, $b\ne0$.

\emph{Step 2. Holomorphic interpolation of the energies.}
We seek a holomorphic function $c_n$ on $D_R\times D_R$, with
positive real part, such that
\[
 c_n(s_j,\overline{s_j})=m_{s_j}\qquad(1\le j\le n).
\]
To this end, we extend the matrix $Q$ in \eqref{eq:node-system}
by treating $\lambda$ and $\bar\lambda$ as independent variables.

Since $D_R$ is simply connected and each element $B_\lambda(e_i,e_k)$ of $Q$ is a harmonic function of $\lambda$ in $D_R$,
it will have a unique harmonic conjugate, denoted by $C_\lambda(e_i,e_k)$, vanishing at the origin. This way we obtain a matrix $H$ with elements $(B_\lambda(e_i,e_k)+iC_\lambda(e_i,e_k))$ that are holomorphic functions of $\lambda$ in $D_R$, such that
$$Q(\lambda)=\frac{H(\lambda)+\overline{H(\lambda)}}{2}.$$
Since $Q$ is symmetric, the uniqueness of the normalized
harmonic conjugates implies that $H$ is also symmetric.

Define
$$G(z,w)=\frac{H(z)+\overline{H(\bar w)}}{2},$$
and note that the elements of $G$ are holomorphic on the bidisk $D_R\times D_R$ and $G$ satisfies
$$G(\lambda,\bar\lambda)=\frac{H(\lambda)+\overline{H(\lambda)}}{2}
=Q(\lambda),\qquad\lambda\in D_R.$$

Since $G$ is symmetric, its conjugate transpose $G^*$ equals $\overline G$.
Therefore
\begin{eqnarray}
\nonumber\frac{G(z,w)+G(z,w)^*}{2}
&=&\frac{H(z)+\overline{H(z)}
         +H(\bar w)+\overline{H(\bar w)}}{4}\\
\label{eq:hermitian}&=&\frac{Q(z)+Q(\bar w)}{2}.
\end{eqnarray}
Since both $Q(z)$ and $Q(\bar w)$ are positive definite,
the Hermitian part
$$\frac{G(z,w)+G(z,w)^*}{2}$$
of $G$ is also positive definite.

To construct the desired holomorphic function $c_n$, we
first observe that \eqref{eq:node-system} and the
invertibility of $Q(s_j)$ give
\[
 x_j=m_{s_j}Q(s_j)^{-1}b.
\]
Multiplying both sides on the left by $b^{\mathsf T}$ and
using $b^{\mathsf T}x_j=1$, we obtain
\[
 1=m_{s_j}b^{\mathsf T}Q(s_j)^{-1}b.
\]
Consequently,
\[
 m_{s_j}=\frac{1}{b^{\mathsf T}Q(s_j)^{-1}b}
 \qquad(1\le j\le n).
\]
Since $G(s_j,\overline{s_j})=Q(s_j)$, this identity suggests
considering the function
\[
 c_n(z,w)=\frac{1}{b^{\mathsf T}G(z,w)^{-1}b}.
\]
We shall show that this function is well defined and
holomorphic on $D_R\times D_R$ and has positive real part.

First, we claim that $G(z,w)$ is invertible at every point
of the bidisk. Indeed, if $G(z,w)v=0$ for some
$v\in\mathbb C^d$, then
\[
 0=\operatorname{Re}\bigl(v^*G(z,w)v\bigr)
 =v^*\frac{G(z,w)+G(z,w)^*}{2}v.
\]
By \eqref{eq:hermitian}, the Hermitian part of $G(z,w)$
is positive definite, and hence $v=0$. Thus $G(z,w)$
has trivial kernel and is therefore invertible.
Since the elements of $G(z,w)$ are holomorphic and
$\det G(z,w)\ne0$ throughout the bidisk, it follows
from Cramer's rule that the elements of $G(z,w)^{-1}$
are holomorphic on $D_R\times D_R$.

We next show that the holomorphic function
\[
 a_n(z,w)=b^{\mathsf T}G(z,w)^{-1}b
\]
has positive real part throughout the bidisk.
Fix $(z,w)\in D_R\times D_R$ and put
\[
 v=G(z,w)^{-1}b.
\]
Since $b\ne0$, we have $v\ne0$.
Furthermore, $G(z,w)v=b$
and, since $b$ is real,
\[
 \begin{aligned}
 \overline{a_n(z,w)}
 &=\overline{b^{\mathsf T}G(z,w)^{-1}b}=\overline{b^{\mathsf T}v}=b^{\mathsf T}\overline v\\
 &=\overline v^{\mathsf T}b=v^*b=v^*G(z,w)v.
 \end{aligned}
\]
Since $v^*G(z,w)v$ is a scalar, we have
\[
 \begin{aligned}
 \overline{v^*G(z,w)v}
 &=(v^*G(z,w)v)^*\\
 &=v^*G(z,w)^*(v^*)^*\\
 &=v^*G(z,w)^*v.
 \end{aligned}
\]
Consequently, taking real parts and using
\eqref{eq:hermitian}, we obtain
\[
 \begin{aligned}
 \operatorname{Re}(a_n(z,w))
 &=\operatorname{Re}\bigl(v^*G(z,w)v\bigr)\\
 &=\frac{v^*G(z,w)v+\overline{v^*G(z,w)v}}{2}\\
 &=\frac{v^*G(z,w)v+v^*G(z,w)^*v}{2}\\
 &=v^*\frac{G(z,w)+G(z,w)^*}{2}v\\
 &=v^*\frac{Q(z)+Q(\bar w)}{2}v\\
 &=\frac12\bigl(v^*Q(z)v+v^*Q(\bar w)v\bigr)\\
 &>0,
 \end{aligned}
\]
where the last inequality follows from the positive
definiteness of $Q(z)$ and $Q(\bar w)$ and the fact
that $v\ne0$. In particular, $a_n$ has no zeros on $D_R\times D_R$.
It follows that
\begin{equation}\label{eq:holomorphic-energy}
 c_n(z,w)=\frac{1}{a_n(z,w)}
 =\frac{1}{b^{\mathsf T}G(z,w)^{-1}b}
\end{equation}
is holomorphic throughout the bidisk. Moreover,
\[
 \begin{aligned}
 \operatorname{Re}c_n(z,w)
 &=\operatorname{Re}\left(\frac{1}{a_n(z,w)}\right)\\
 &=\operatorname{Re}\left(
   \frac{\overline{a_n(z,w)}}{|a_n(z,w)|^2}\right)\\
 &=\frac{\operatorname{Re}a_n(z,w)}{|a_n(z,w)|^2}>0.
 \end{aligned}
\]

Finally, for every $1\le j\le n$, recalling that
$G(s_j,\overline{s_j})=Q(s_j)$, we obtain
\[
 \begin{aligned}
 c_n(s_j,\overline{s_j})
 &=\frac{1}{b^{\mathsf T}
    G(s_j,\overline{s_j})^{-1}b}\\
 &=\frac{1}{b^{\mathsf T}Q(s_j)^{-1}b}\\
 &=m_{s_j}.
 \end{aligned}
\]
This completes the construction of the desired
holomorphic interpolating function.

\emph{Step 3. Passing to the limit.}
For each $n\ge1$, define
\[
 F_n(z,w)=M\exp\bigl(-c_n(z,w)\bigr).
\]
By Step~2, $c_n$ is holomorphic on $D_R\times D_R$ and has
positive real part. Hence $F_n$ is holomorphic there and
\[
 |F_n(z,w)|=M\exp\bigl(-\operatorname{Re}(c_n(z,w))\bigr)<M.
\]
Moreover, for $1\le j\le n$, the interpolation property of $c_n$
and \eqref{eq:min-energy} give
\[
 \begin{aligned}
 F_n(s_j,\overline{s_j})
 &=M\exp\bigl(-c_n(s_j,\overline{s_j})\bigr)\\
 &=M\exp(-m_{s_j})\\
 &=M\exp\bigl(-\log M-V(s_j)\bigr)\\
 &=e^{-V(s_j)}=F(s_j).
 \end{aligned}
\]

Since $M$ was chosen independently of $n$, the family $(F_n)$
is uniformly bounded on the entire bidisk. By Montel's theorem
\cite[Theorem~1.4.31]{scheidemann}, there is a subsequence
$(F_{n_k})$ converging uniformly on compact subsets of
$D_R\times D_R$ to a holomorphic function $\mathcal F$.

Fix $j\ge1$. Since $n_k\to\infty$, we have $n_k\ge j$ for all
sufficiently large $k$. Thus $F_{n_k}(s_j,\overline{s_j})$
is eventually equal to $F(s_j)$, and consequently
\[
 \mathcal F(s_j,\overline{s_j})
 =\lim_{k\to\infty}F_{n_k}(s_j,\overline{s_j})=F(s_j).
\]
As $j$ was arbitrary, $\mathcal F$ interpolates
$F$ at every point of the dense sequence $(s_j)$.

Now fix $\lambda\in D_R$ and choose a subsequence
$(s_{j_\ell})$ converging to $\lambda$. The function $\mathcal F$
is continuous on the bidisk, and $F$ is continuous on $D_R$ by
the theorem of Ransford, Younsi and Ai
\cite[Theorem~1.3]{holomorphic-motion}. Hence
\[
 \begin{aligned}
 \mathcal F(\lambda,\bar\lambda)
 &=\lim_{\ell\to\infty}
   \mathcal F(s_{j_\ell},\overline{s_{j_\ell}})\\
 &=\lim_{\ell\to\infty}F(s_{j_\ell})=F(\lambda).
 \end{aligned}
\]
Since $\mathcal F$ is holomorphic on $D_R\times D_R$, from the above equality it follows that $F$ is real analytic on $D_R$. Then, the
composition $V=-\log F$ is also real analytic on $D_R$.
Since $0<R<1$ was arbitrary, we conclude that both functions are real analytic on $\mathbb D$.\qed

\section*{Acknowledgement}

The author used ChatGPT as an auxiliary tool to explore alternative approaches for the proof of Theorem \ref{thm:motion}, starting with the logarithmic energy of transported measures under holomorphic motions, as they have been examined in \cite{pouliasis}. All mathematical results were independently established and verified by the author, who takes full responsibility for the content of the paper.

\end{document}